\documentclass[11pt,reqno,oneside]{amsart}
\usepackage[a4paper,hmargin=30mm,top=24mm,bottom=24mm,headheight=13pt,headsep=13pt]{geometry}
\usepackage{amsmath,amssymb,amsthm}
\usepackage{microtype}
\usepackage{tikz}
\usepackage{hyperref}
\usepackage{float}
\definecolor{inkblue}{RGB}{25,66,88}
\hypersetup{colorlinks=true,linkcolor=inkblue,citecolor=inkblue,urlcolor=inkblue,
  pdftitle={The expected area of the convex hull of hyperbolic Brownian motion},
  pdfsubject={Geometric probability on the hyperbolic plane},
  pdfkeywords={Brownian motion, geodesic convex hull, expected area, Cauchy formula, Laplace transform}}
\numberwithin{equation}{section}
\newtheorem{theorem}{Theorem}[section]
\newtheorem{corollary}[theorem]{Corollary}
\newtheorem{proposition}[theorem]{Proposition}
\newtheorem{lemma}[theorem]{Lemma}
\theoremstyle{definition}
\newtheorem{example}[theorem]{Example}
\theoremstyle{remark}
\newtheorem*{remark}{Remark}
\newcommand{\HH}{\mathbb H^2}

\newcommand{\E}{\mathbb E}
\newcommand{\Prob}{\mathbb P}
\newcommand{\dd}{\,\mathrm d}
\newcommand{\area}{\operatorname{Area}}
\newcommand{\per}{\operatorname{Per}}
\newcommand{\conv}{\operatorname{conv}_{\mathbb H}}
\DeclareMathOperator*{\argmax}{arg\,max}

\title[Expected area of a hyperbolic Brownian hull]
 {The expected area of the convex hull\\ of hyperbolic Brownian motion}
\author[A. S. Bolotin]{Artyom S. Bolotin}
\address{St. Petersburg Department of the Steklov Mathematical Institute of the Russian Academy of Sciences, 27 Fontanka, St. Petersburg 191023, Russia}
\email{bolotin2003@yandex.ru}

\begin{document}

\begin{abstract}
Consider hyperbolic Brownian motion started at \(i\) in the upper
half-plane of curvature \(-1\). Up to time \(t\), its path has an almost
surely unique rightmost point. We show that the mean area of the geodesic
convex hull is \(2\pi\) times the expected height of this point minus
\(2\pi\). The geometric step writes Gauss--Bonnet in terms of the
ideal endpoint of a supporting geodesic and applies to every nonempty
compact convex set. The Brownian clock gives a convolution for the mean
area. At fixed time, Laplace inversion gives one-dimensional integral
formulas with positive weights for both the mean area and the mean
perimeter, so both can be evaluated by numerical quadrature. At an independent
exponential time of mean one the mean area is \(\pi^3/4-2\pi\). At deterministic
time \(t\) it is \(\pi t/2-\pi t^2/32+O(t^3)\) as \(t\downarrow0\)
and \(4t/\pi+32\log 2/\pi-2\pi+o(1)\) as \(t\to\infty\).
\end{abstract}
\maketitle

\section{Introduction and main results}\label{sec:intro}

Let \(B\) be Brownian motion with generator \(\tfrac12\Delta_{\mathbb H}\)
on the complete simply connected surface \(\HH\) of curvature \(-1\).
It starts at a fixed point \(o\). Write
\[
 H_t=\conv\{B_s:0\le s\le t\},\qquad
 a(t)=\E\,\area(H_t),\qquad \ell(t)=\E\,\per(H_t),
\]
where the hull is closed and both area and perimeter are hyperbolic.
By isometry invariance the choice of \(o\) is immaterial.

In the Euclidean plane, the mean area of the Brownian hull is exactly
\(\pi t/2\), as shown by El Bachir \cite{ElBachir}. Eldan's volume formula
\cite[Theorem~1.1]{Eldan} gives the corresponding result in every
dimension. In the hyperbolic plane the curvature fixes a length scale,
so Brownian scaling no longer determines the dependence on time.
In the upper half-plane model the horizontal and vertical coordinates
of \(B_t\) are \(X_t\) and \(Y_t>0\). We write \(B_t=X_t+iY_t\)
and take \(B_0=i\). Bhattacharjee, Versendaal and Wade
\cite[Theorems~1 and 2]{BVW} showed that the mean perimeter is
\(2\pi\) times the expected horizontal maximum. They expressed this
expectation in terms of an exponential functional of a standard real
Brownian motion \(W\), obtaining
\begin{equation}\label{eq:functional}
 \ell(t)=2\pi\,\E\max_{0\le s\le t}X_s
        =\sqrt{8\pi}\,\E\sqrt{I_t},\qquad
 I_t=\int_0^t e^{2W_s-s}\dd s .
\end{equation}

For the area we need the height at the same point. Let \(\tau_t\) be
the almost surely unique time at which \(X_s\) reaches its maximum
on \([0,t]\). Proposition~\ref{prop:height} gives
\[
 a(t)+2\pi=2\pi\,\E Y_{\tau_t}.
\]
Theorem~\ref{thm:cauchy-area} explains this identity. In the direction
of a supporting geodesic, the integrand in the Gauss--Bonnet area
formula is the height of the contact point. For a Brownian hull we
can read this height directly from the path.

With \(W\) driving the vertical coordinate, \(I_t\) is the quadratic
variation of \(X\) up to time \(t\). The conditional arcsine law in
this clock leads to a convolution involving its negative half-moment
\(F(t)=\E[I_t^{-1/2}]\), \(t>0\). We write
\((f*g)(t)=\int_0^t f(s)g(t-s)\dd s\) whenever the integral exists.

\begin{theorem}\label{thm:area}
The mean area is finite for \(t>0\), and the mean perimeter has derivative
\(\ell'(t)=\sqrt{2\pi}\,F(t)\). For every \(t>0\),
\begin{align}
 a(t)+2\pi &= 2(F*F)(t) \label{eq:area}\\
           &= \frac1\pi(\ell'*\ell')(t). \label{eq:perarea}
\end{align}
\end{theorem}

\begin{corollary}\label{cor:exp}
Let \(T_\lambda\) be exponential with rate \(\lambda>0\), independent
of \(B\), and write
\(\widehat a(\lambda)=\int_0^\infty e^{-\lambda t}a(t)\dd t\). Then
\begin{align}
 \E\,\area(H_{T_\lambda})
  =\lambda\widehat a(\lambda)
  &=\frac{\lambda}{\pi}\bigl(\E\,\per(H_{T_\lambda})\bigr)^2-2\pi
       \label{eq:exp-per}\\
  &=\frac{4\pi}{\lambda}
    \left[
      \frac{\Gamma\bigl((\sqrt{1+8\lambda}+3)/4\bigr)}
           {\Gamma\bigl((\sqrt{1+8\lambda}+1)/4\bigr)}
    \right]^{\!4}-2\pi .
       \label{eq:transform}
\end{align}
In particular, \(\E\,\area(H_{T_1})=\pi^3/4-2\pi\). The corresponding
perimeter mean is \(\pi^2/2\) \cite[Corollary~1]{BVW}.
\end{corollary}

Bhattacharjee, Versendaal and Wade note that their fixed-time perimeter
integral is difficult to evaluate numerically even at \(t=1\)
\cite[Section~1.2 and Eqs.~(42)--(43)]{BVW}. We invert their
exponential-time perimeter formula \cite[Corollary~1]{BVW} together
with the area transform \eqref{eq:transform}.

\begin{theorem}[Fixed-time area and perimeter]\label{thm:fixed-time}
With \(b=\sqrt{8s-1}/4\) for \(s>1/8\), put
\[
 w_a(s)=\frac{2\sinh(2\pi b)}{\pi^4s^2}
             \left|\Gamma(\tfrac34+ib)\right|^8,\qquad
 w_\ell(s)=\frac{\sinh(2\pi b)}{\pi^2s^2}
             \left|\Gamma(\tfrac34+ib)\right|^4 .
\]
Then for every \(t\ge0\),
\begin{align}
 a(t)&=\frac{4t}{\pi}
       +\int_{1/8}^\infty (1-e^{-st})\,w_a(s)\dd s ,
       \label{eq:fixed-area}\\
 \ell(t)&=2t
       +\int_{1/8}^\infty (1-e^{-st})\,w_\ell(s)\dd s .
       \label{eq:fixed-perimeter}
\end{align}
\end{theorem}

Each mean can therefore be evaluated by a single quadrature with a
positive weight, as in Example~\ref{ex:fixed-unit}.

\begin{theorem}\label{thm:asym}
At zero and at infinity, respectively, the mean area satisfies
\begin{align}
 a(t)&=\frac{\pi}{2}t-\frac{\pi}{32}t^2+O(t^3)
                         &&(t\downarrow0),\label{eq:short}\\
 a(t)&=\frac4\pi t+\frac{32\log 2}{\pi}-2\pi+o(1)
                         &&(t\to\infty).\label{eq:long}
\end{align}
\end{theorem}

The leading term in \eqref{eq:short} is the Euclidean mean area.
For \(\kappa>0\), rescaling the metric tensor by \(\kappa^{-2}\)
gives curvature \(-\kappa^2\), scales area by \(\kappa^{-2}\), and
scales the Brownian generator by \(\kappa^2\). Thus
\(a_\kappa(t)=\kappa^{-2}a(\kappa^2t)\), whose quadratic term is
\(-\pi\kappa^2t^2/32\).

\section{The hyperbolic plane and its Brownian motion}\label{sec:prelim}

The three models below are isometric descriptions of the hyperbolic
plane of curvature \(-1\). We use the upper half-plane for Brownian
motion, the Klein disk to draw supporting lines, and the Poincar\'e
disk to measure angles.

\subsection{Models, segments and supporting lines}
The upper half-plane consists of the points \(w=x+iy\) with \(y>0\).
The Poincar\'e and Klein disks both use the open unit disk. If \(z\)
is the Poincar\'e coordinate of a point, its Klein coordinate is
\(q=2z/(1+|z|^2)\). Writing \(q=\rho e^{i\beta}\), the three
expressions for the same Riemannian metric are
\[
\begin{aligned}
 \text{upper half-plane}\qquad ds^2
     &=\frac{{\mathrm d}x^2+{\mathrm d}y^2}{y^2},\\
 \text{Poincar\'e disk}\qquad ds^2
     &=\frac{4|{\mathrm d}z|^2}{(1-|z|^2)^2},\\
 \text{Klein disk}\qquad ds^2
     &=\frac{{\mathrm d}\rho^2}{(1-\rho^2)^2}
       +\frac{\rho^2\,{\mathrm d}\beta^2}{1-\rho^2}.
\end{aligned}
\]
The ideal boundary (the \emph{absolute}) is the unit circle in either
disk and the extended real line in the half-plane. Its points specify
directions at infinity. We take the disk centre and the half-plane
point \(i\) to represent the same base point \(o\).

The segment joining two points is the shortest geodesic arc between
them. A set is convex if it contains the segment between each pair
of its points. Its closed convex hull is the smallest closed convex
set containing it. A convex body is a compact convex set with
nonempty interior. A supporting geodesic meets the set and leaves
it in one closed half-plane.

In the Klein disk, geodesics are straight chords, so hyperbolic and
Euclidean convex hulls coincide in these coordinates. In the Poincar\'e
disk, geodesics are diameters or circular arcs perpendicular to the
unit circle, and Euclidean angles give the hyperbolic angles.
For a convex geodesic polygon \(Q\) with interior angles \(\alpha_j\),
polygonal Gauss--Bonnet \cite[Theorem~7.15.1]{Beardon} gives
\begin{equation}\label{eq:polygon-area}
 \area(Q)+2\pi=\sum_j(\pi-\alpha_j).
\end{equation}

\subsection{Putting a supporting geodesic upright}
Fix an ideal endpoint \(e^{i\varphi}\). The map
\begin{equation}\label{eq:poisson}
 T_\varphi(z)=i\,\frac{e^{i\varphi}+z}{e^{i\varphi}-z},
 \qquad
 \operatorname{Im}T_\varphi(z)=\frac{1-|z|^2}{|e^{i\varphi}-z|^2}
\end{equation}
is an isometry from the Poincar\'e disk to the upper half-plane.
It sends \(o\) to \(i\) and \(e^{i\varphi}\) to infinity.

\begin{figure}[H]
\centering
\begin{tikzpicture}[x=1.64cm,y=1.64cm,line cap=round,line join=round,
  every node/.style={font=\small,inner sep=1.4pt},
  body/.style={fill=black!10,draw=black!78,thick},
  support/.style={draw=inkblue,line width=1pt},
  contact/.style={fill=inkblue}]
\begin{scope}
  \draw[black!55] (0,0) circle (1);
  \path[body] (-0.8000000,-0.2400000) -- (-0.1200000,-0.8400000) -- (0.6600000,-0.4500000)
    -- (0.4800000,0.4000000) -- (-0.3800000,0.6200000) -- cycle;
  \draw[support] (0.9756098,-0.2195122) -- (0,1);
  \draw[support,->] (0.3121951,0.6097561) -- (0.1365854,0.8292683);
  \fill[contact] (0,1) circle (1.3pt) node[above] {\(e^{i\varphi}\)};
  \fill[contact] (0.4800000,0.4000000) circle (1.6pt) node[right,xshift=1pt] {\(v\)};
  \fill (0,0) circle (1pt) node[below right] {\(o\)};
  \node at (-.34,.07) {\(K\)};
  \node at (0,-1.66) {Klein disk};
\end{scope}
\begin{scope}[shift={(2.68,0)}]
  \draw[black!55] (0,0) circle (1);
  \path[body] (-0.5161593,-0.1548478)
    arc[start angle=65.2144001,end angle=30.7300811,radius=0.9939235]
    arc[start angle=134.4781998,end angle=102.8812487,radius=1.0269223]
    arc[start angle=-154.2296949,end angle=-174.2799892,radius=1.5087994]
    arc[start angle=-97.4173496,end angle=-114.8207860,radius=1.7024351]
    arc[start angle=-15.6692645,end angle=-42.5341777,radius=1.2870831]
    -- cycle;
  \draw[support] (0.9756098,-0.2195122) arc[start angle=-102.6803835,end angle=-180.0000000,radius=1.2500000];
  \draw[support,->] (0.1077940,0.4921955) arc[start angle=-156.0309189,end angle=-169.9484499,radius=1.2500000];
  \fill[contact] (0,1) circle (1.3pt) node[above] {\(e^{i\varphi}\)};
  \draw[black!65,thin] (0.1217992,0.2505205) arc[start angle=170.0576938,end angle=278.5692664,radius=0.1500000];
  \fill[contact] (0.2695465,0.2246221) circle (1.6pt) node[right,xshift=1.3pt] {\(v\)};
  \fill (0,0) circle (1pt) node[below left] {\(o\)};
  \node at (0,-1.66) {Poincar\'e disk};
\end{scope}
\begin{scope}[shift={(5.65,-1.02)}]
  \draw[black!55] (-1.10,0)--(1.59,0);
  \path[body] (-0.6451613,0.4434751)
    arc[start angle=113.3789184,end angle=36.5293104,radius=0.4831406]
    arc[start angle=140.2774291,end angle=67.2149628,radius=0.4499996]
    arc[start angle=170.1040192,end angle=147.3817947,radius=2.4140791]
    arc[start angle=44.2444343,end angle=104.4037928,radius=1.8650458]
    arc[start angle=23.5553143,end angle=5.6303406,radius=4.5201866]
    -- cycle;
  \draw[support,->] (.8,0)--(.8,2.05) node[above] {\(\infty\)};
  \fill[contact] (0.8000000,1.3012814) circle (1.6pt) node[above right,xshift=.7pt] {\(v\)};
  \fill (0,1) circle (1pt) node[below left] {\(i\)};
  \draw[dashed,black!50] (.8,1.301281)--(1.19,1.301281);
  \draw[black!70,<->] (1.16,.02)--(1.16,1.301281)
    node[midway,right] {\(y_K(\varphi)\)};
  \draw[black!55] (0,.04)--(0,-.16) (.8,0)--(.8,-.16);
  \draw[black!70,<->] (0,-.11)--(.8,-.11) node[midway,below] {\(x_K(\varphi)\)};
  \node[above left] at (0,0) {\(0\)};
  \node at (.25,-.64) {Upper half-plane};
\end{scope}
\end{tikzpicture}
\caption{One pentagon and one supporting geodesic in three models.
The support touches \(K\) at \(v\) in every panel. The Klein disk shows
which side contains \(K\). In the Poincar\'e disk the marked angle at
\(v\) is its hyperbolic interior angle. Sending \(e^{i\varphi}\) to
infinity makes the support vertical, so the coordinates of \(v\) give
\(x_K(\varphi)\) and \(y_K(\varphi)\).}\label{fig:support}
\end{figure}
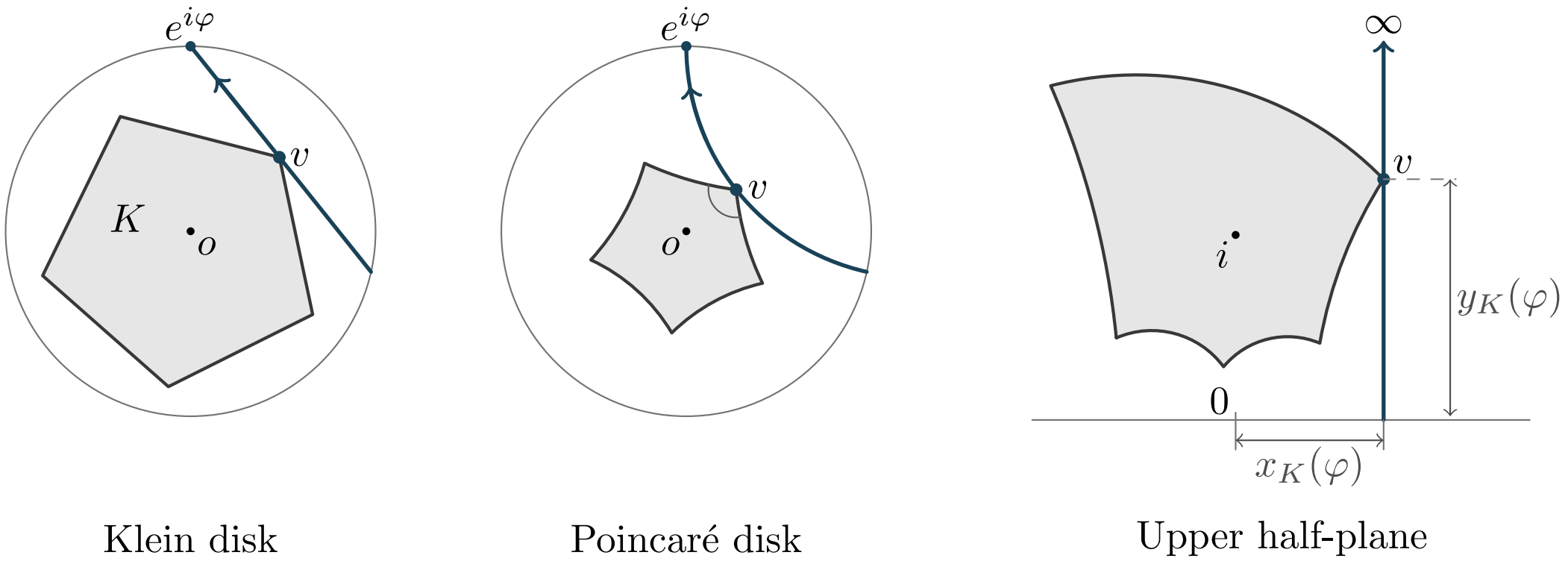

Half-plane geodesics are vertical lines or semicircles centred on
the real axis. Those directed towards infinity point straight up.
The support with the body on its left is therefore the rightmost
vertical line meeting it. Figure~\ref{fig:support} follows its contact
point \(v\) through all three models.

The half-plane metric gives the area element
\({\mathrm d}x\,{\mathrm d}y/y^2\). For the model conventions see
\cite[Chapter~7]{Beardon} and \cite[Section~2.1]{BVW}.

\subsection{Brownian motion and the horizontal clock}\label{sec:clock}
Hyperbolic Brownian motion has generator \(\tfrac12\Delta_{\mathbb H}\),
where \(\Delta_{\mathbb H}\) is the Laplacian for the hyperbolic
metric. Its law from \(o\) is invariant under rotations about \(o\).
In the upper half-plane the generator is
\(\tfrac12 y^2(\partial_x^2+\partial_y^2)\). Thus a path from
\(i=(0,1)\) has coordinates driven by two independent standard Brownian
motions \(V,W\) through the equations
\[
 {\mathrm d}X_s=Y_s\,{\mathrm d}V_s,\qquad
 {\mathrm d}Y_s=Y_s\,{\mathrm d}W_s.
\]
Solving the vertical equation first gives \cite[Section~3.1]{BVW}
\begin{equation}\label{eq:halfplane}
 Y_s=e^{W_s-s/2},\qquad
 X_s=\int_0^sY_u\dd V_u,\qquad I_s=\int_0^sY_u^2\dd u.
\end{equation}
Once the vertical path \(Y\) is fixed, \(X\) is centred Gaussian with
covariance \(I_{\min(s,u)}\) at times \(s,u\). In other words, its
conditional law is that of an ordinary Brownian motion run on the
clock \(I_s\). This clock is strictly increasing.

On a fixed interval \([0,b]\), an ordinary Brownian motion attains
its maximum at an almost surely unique time \(\sigma_b\).
L\'evy's arcsine law gives \cite[Theorems~2.11 and 5.26(b)]{MP}
\begin{equation}\label{eq:arcsine}
 \Prob(\sigma_b\in{\mathrm d}u)
 =\frac{{\mathrm d}u}{\pi\sqrt{u(b-u)}},\qquad 0<u<b .
\end{equation}
Conditional on \(Y\), this law with \(b=I_t\) locates the horizontal maximum.

\section{Area from the height of a supporting point}\label{sec:height}

\subsection{Two coordinates of one contact}
Let \(K\) be a nonempty compact geodesically convex set. Choose
a direction \(e^{i\varphi}\) and apply \(T_\varphi\) from
\eqref{eq:poisson}. Slide a vertical line from right to left until it
first touches \(T_\varphi K\). Write \(x_K(\varphi)\) for the
horizontal position of this line and \(y_K(\varphi)\) for the height
of the contact point. We call \(y_K\) the \emph{support height}.
If a whole segment touches the line, use its upper endpoint. With
the base point \(o\) fixed, these two coordinates are
\[
 x_K(\varphi)=\max_{w\in T_\varphi K}\operatorname{Re}w,\qquad
 y_K(\varphi)=\max\{y:x_K(\varphi)+iy\in T_\varphi K\}.
\]
At the contact point \(v\) in the Poincar\'e disk, the height is the Poisson kernel
\(y_K(\varphi)=\operatorname{Im}T_\varphi(v)=P_v(e^{i\varphi})\)
from \eqref{eq:poisson}. It is positive. The horizontal position is
signed, since the body may lie to the left of \(i\).

For a convex body the one-sided Cauchy formula of Alexander, Berg and
Foote \cite[Theorems~4.2--4.3]{ABF} is
\begin{equation}\label{eq:cauchy-perimeter}
 \per(K)=\int_0^{2\pi}x_K(\varphi)\dd\varphi
        =\int_0^{2\pi}\sinh d(\varphi)\dd\varphi ,
\end{equation}
where \(d(\varphi)\) is the signed distance from \(o\) to the support.
It is positive when \(o\) lies strictly to the left of the oriented
support. The vertical coordinate gives the corresponding formula for area.

\begin{samepage}
\begin{theorem}[Area from the support height]\label{thm:cauchy-area}
For every nonempty compact geodesically convex set \(K\),
\begin{equation}\label{eq:cauchy-area}
 \area(K)+2\pi=\int_0^{2\pi}y_K(\varphi)\dd\varphi .
\end{equation}
The function \(x_K\) is Lipschitz. At each of its differentiability
angles the contact is unique and
\begin{equation}\label{eq:support-height}
 y_K(\varphi)=\sqrt{1+x_K(\varphi)^2+2x_K'(\varphi)} .
\end{equation}
In particular this expression for the height holds almost everywhere.
\end{theorem}
\end{samepage}

\begin{example}[A hyperbolic disk]\label{ex:disk}
Let \(K\) be the disk of hyperbolic radius \(r\) centred at \(o\).
In every direction its half-plane image has equation
\(x^2+(y-\cosh r)^2\le\sinh^2r\). Its rightmost point is therefore
\((x_K(\varphi),y_K(\varphi))=(\sinh r,\cosh r)\).
Integrating the two coordinates gives
\[
 \per(K)=2\pi\sinh r,\qquad \area(K)=2\pi(\cosh r-1).
\]
\end{example}

For a smooth convex boundary of positive geodesic curvature \(\kappa_g\)
enclosing \(o\), let \(p(\theta)\) be its Euclidean support function in
the Klein disk, with outward normal angle \(\theta\). In these coordinates
the local formulas of Alexander, Berg and Foote
\cite[\href{https://arxiv.org/pdf/math/0503313\#page=19}{Theorem~5.1}
and \href{https://arxiv.org/pdf/math/0503313\#page=21}{Section~6}]{ABF} give
\[
 \kappa_g\dd s
 =\frac{\sqrt{1-p^2-(p')^2}}{1-p^2}\dd\theta
 =y_K(\varphi)\dd\varphi,
 \qquad \varphi=\theta+\arccos p(\theta).
\]
Bertrand and Castillon
\cite[\href{https://arxiv.org/pdf/1903.06502\#page=13}{Remark~2.6 of the preprint}]{BC}
express this measure in terms of the radial directions of the contact
points, also for nonsmooth convex bodies. By Gauss--Bonnet its total
mass is \(2\pi+\area(K)\). In the normal angle \(\theta\) this gives Drach's
area formula for \(\lambda\)-convex curves
\cite[\href{https://arxiv.org/pdf/1402.2688\#page=4}{Eq.~(2.2) of the preprint}]{Drach}.
Equation~\eqref{eq:cauchy-area} is the same integral in the ideal endpoint angle \(\varphi\).

Our elementary proof is independent of these formulas. It identifies
each polygonal vertex's contribution with its exterior angle, applies
Gauss--Bonnet \eqref{eq:polygon-area}, and passes to general compact
convex sets by approximation.

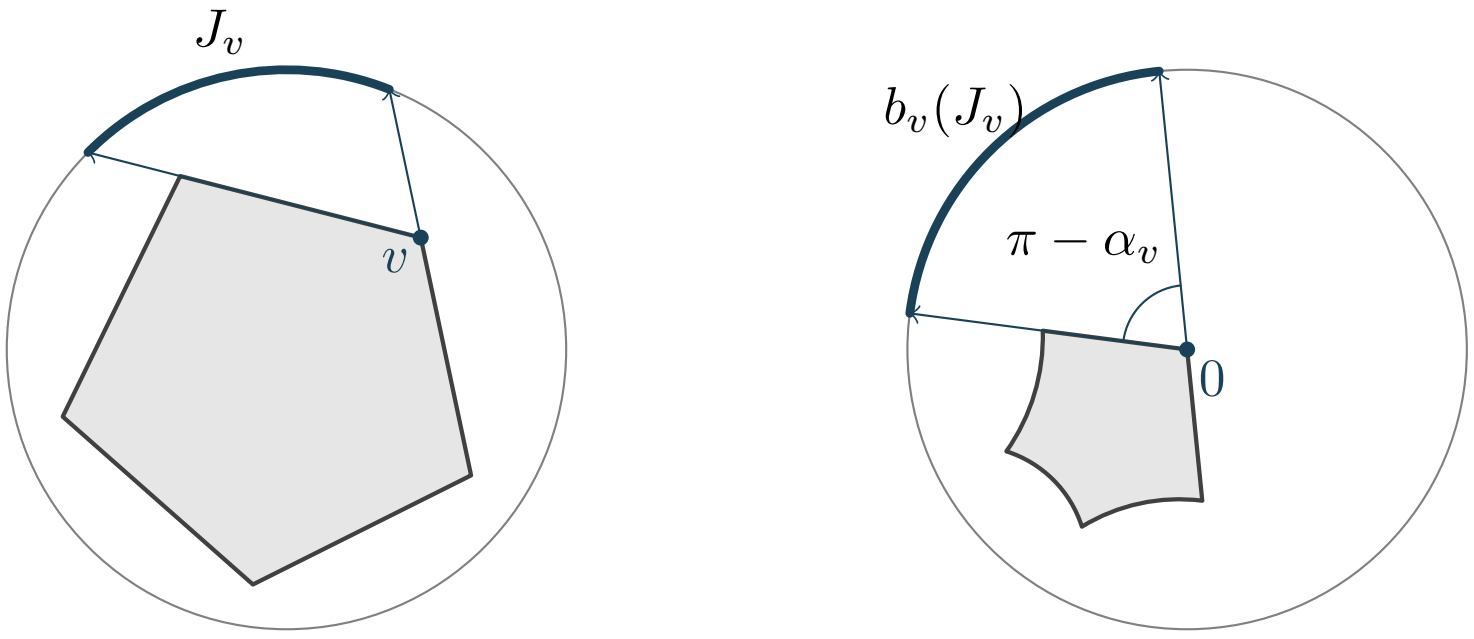
\begin{figure}[H]
\centering
\begin{tikzpicture}[x=1.85cm,y=1.85cm,line cap=round,line join=round,
                     every node/.style={font=\small,inner sep=2pt}]
\begin{scope}
  \draw[black!50] (0,0) circle (1);
  \path[fill=black!10,draw=black!75,thick] (-0.800000,-0.240000)
    -- (-0.120000,-0.840000)
    -- (0.660000,-0.450000)
    -- (0.480000,0.400000)
    -- (-0.380000,0.620000)
    -- (-0.800000,-0.240000) -- cycle;
  \draw[inkblue,->] (0.480000,0.400000) -- (68.421018:1);
  \draw[inkblue,->] (0.480000,0.400000) -- (135.220951:1);
  \draw[inkblue,line width=1.65pt] (68.421018:1) arc (68.421018:135.220951:1);
  \fill[inkblue] (0.480000,0.400000) circle (1.5pt) node[below left] {\(v\)};
  \node at (101.820985:1.16) {\(J_v\)};
\end{scope}
\begin{scope}[shift={(3.22,0)}]
  \draw[black!50] (0,0) circle (1);
  \path[fill=black!10,draw=black!75,thick] (-0.646291,-0.364104)
    arc[start angle=72.448028,end angle=17.726412,radius=0.414843]
    arc[start angle=121.474531,end angle=82.830954,radius=0.665314]
    -- (0.000000,0.000000)
    -- (-0.516210,0.067203)
    arc[start angle=1.734172,end angle=-35.300550,radius=0.709238] -- cycle;
  \draw[inkblue,->] (0,0)--(95.720011:1);
  \draw[inkblue,->] (0,0)--(172.582650:1);
  \draw[inkblue,line width=1.65pt] (95.720011:1) arc (95.720011:172.582650:1);
  \draw[inkblue,thin] (95.720011:.23) arc (95.720011:172.582650:.23);
  \node at (134.151331:.53) {\(\pi-\alpha_v\)};
  \node at (134.151331:1.19) {\(b_v(J_v)\)};
  \fill[inkblue] (0,0) circle (1.5pt) node[below right] {\(0\)};
\end{scope}
\end{tikzpicture}
\caption{The supporting directions at one vertex. The adjacent sides
bound an arc \(J_v\) of ideal endpoints in the Klein disk (left).
Moving \(v\) to the centre of the Poincar\'e disk (right) makes the
angular length of its image equal to the exterior angle \(\pi-\alpha_v\).}
\label{fig:vertex}
\end{figure}

\begin{proof}[Proof of Theorem~\ref{thm:cauchy-area}]
Suppose first that \(K\) is a polygon. At a vertex \(v\) with interior
angle \(\alpha_v\), the supporting geodesics that keep \(K\) on their left
sweep through the exterior angle \(\pi-\alpha_v\). Their forward endpoints
fill an arc \(J_v\) of the ideal circle. The arcs for consecutive vertices
meet at the forward endpoint of their common edge and together cover
the circle once.

Move \(v\) to the centre of the Poincar\'e disk by the isometry
\(b_v(z)=(z-v)/(1-\bar v z)\), as in Figure~\ref{fig:vertex}. Now
the arc \(b_v(J_v)\) has angular length \(\pi-\alpha_v\). On the
interior of \(J_v\) the contact point is \(v\), so
\[
 \frac{{\mathrm d}}{{\mathrm d}\varphi}\arg b_v(e^{i\varphi})
 =\frac{1-|v|^2}{|e^{i\varphi}-v|^2}=y_K(\varphi).
\]
Integrating over each arc and summing gives
\[
 \int_0^{2\pi}y_K(\varphi)\dd\varphi
 =\sum_v\int_{J_v}y_K(\varphi)\dd\varphi
 =\sum_v(\pi-\alpha_v)=2\pi+\area(K)
\]
by \eqref{eq:polygon-area}.

For a general compact convex set we first locate the angles with a unique
contact. Fix \(z\in K\) and write \(T_\varphi(z)=x+iy\).
Differentiation of \eqref{eq:poisson} gives
\[
 \partial_\varphi T_\varphi=-\tfrac12(1+T_\varphi^2),\qquad
 2\,\partial_\varphi x=y^2-x^2-1 .
\]
Compactness bounds the derivative uniformly in \(z\), so the maximum
\(x_K\) is Lipschitz. At any angle where \(x_K\) is differentiable,
each contact point gives \(x_K'=\partial_\varphi x\), since
\(x_K-x\) has a minimum of zero there. Thus all contacts have the same
positive height, given by \eqref{eq:support-height}. They coincide.

In the Klein disk take a convex polygon that contains \(K\) in its
interior and lies inside the unit disk. Choose a dense sequence of
normal directions. For \(K_n\), intersect the polygon with the first
\(n\) supporting half-planes of \(K\), each translated outwards by
Euclidean distance \(1/n\). Then \(K_n\downarrow K\) and
\(\area(K_n)\to\area(K)\), even when \(K\) has empty interior.
At each angle with unique contact, compactness gives
\(y_{K_n}(\varphi)\to y_K(\varphi)\). In Poincar\'e coordinates
all the polygons lie in some disk \(|z|\le r<1\), so
\eqref{eq:poisson} bounds the heights by \((1+r)/(1-r)\).
Dominated convergence proves \eqref{eq:cauchy-area}.
\end{proof}

\subsection{The support height of a Brownian hull}
In direction \(\varphi=0\), write \((X_s,Y_s)\) for the coordinates
of the Brownian path in the half-plane. The rightmost vertical support
meets the path when its horizontal coordinate reaches its maximum.

\begin{proposition}\label{prop:height}
For \(t>0\) let \(\tau_t=\argmax_{0\le s\le t}X_s\). This time is
almost surely unique, and
\begin{equation}\label{eq:height}
 \ell(t)=2\pi\,\E X_{\tau_t},\qquad
 a(t)+2\pi=2\pi\,\E Y_{\tau_t}.
\end{equation}
\end{proposition}
\begin{proof}
Given \(Y\), \(X\) is a Brownian motion on the strictly increasing clock
\(I\). Its maximum on \([0,t]\) therefore occurs at a unique time by
Section~\ref{sec:clock}.

In the Klein disk, a line supporting the convex hull meets it in the
convex hull of the path points on that line. This follows by taking
the scalar product with its normal in a convex combination. There is
just one such path point at the horizontal maximum, so
\[
  (x_{H_t}(0),y_{H_t}(0))=(X_{\tau_t},Y_{\tau_t})\quad
  \hbox{almost surely}.
\]
Rotating the disk preserves the law of the path. Thus each direction
gives the same expected coordinates. Both coordinate functions are
measurable. Under convergence of the body in Hausdorff distance and
of the angle, the maximum \(x_K\) is continuous and the upper
contact height \(y_K\) is upper semicontinuous by compactness.
The compact path has compact convex hull in Klein coordinates, so
Theorem~\ref{thm:cauchy-area} applies. Rotation invariance and Tonelli's
theorem give \(a(t)+2\pi=2\pi\,\E Y_{\tau_t}\). The expectation is
finite since \(Y_{\tau_t}\le \exp(\sup_{s\le t}|W_s|)\). Bhattacharjee, Versendaal and Wade \cite[Theorem~2]{BVW} give
the perimeter identity in \eqref{eq:height}.
\end{proof}

\section{The convolution at deterministic time}\label{sec:conv}

For \(0<s\le T\) the bound
\begin{equation}\label{eq:bound}
 I_s^{-1/2}
 \le s^{-1/2}\exp\!\left(\sup_{u\le T}|W_u|+T/2\right)
\end{equation}
shows that \(F(s)\le C_Ts^{-1/2}\). Since \(I_s\) is increasing and
continuous, \(F\) is nonincreasing and continuous on \((0,\infty)\)
by dominated convergence. The convolution in \eqref{eq:area} is finite
since \(\int_0^t [s(t-s)]^{-1/2}\dd s=\pi\).

\begin{lemma}\label{lem:reversal}
For \(s>0\),
\begin{equation}\label{eq:reversal}
 \E\!\left[Y_s^2I_s^{-1/2}\right]=F(s).
\end{equation}
\end{lemma}
\begin{proof}
On the Brownian path up to time \(s\), let \(Q\) have density
\(Y_s=e^{W_s-s/2}\) relative to \(\Prob\). By Girsanov's theorem with
constant drift \(1\) \cite[Remark~1.43]{MP}, the process
\(\widetilde W_u=W_u-u\), \(0\le u\le s\), is standard Brownian motion
under \(Q\).
Changing variables \(u=s-v\) gives
\[
 \frac{I_s}{Y_s^2}
   =\int_0^s\exp\!\bigl(-2(\widetilde W_s-\widetilde W_{s-v})-v\bigr)\dd v .
\]
The process \(v\mapsto-(\widetilde W_s-\widetilde W_{s-v})\) is itself
standard Brownian motion under \(Q\), by stationary independent Gaussian
increments. Hence \(I_s/Y_s^2\) under \(Q\) has the law of \(I_s\) under
\(\Prob\). Taking the negative half-moment and changing measure gives
\(\E_Q[(I_s/Y_s^2)^{-1/2}]=\E[Y_s^2 I_s^{-1/2}]=F(s)\).
\end{proof}

\begin{proof}[Proof of Theorem~\ref{thm:area}]
By the conditional time change in Section~\ref{sec:clock},
\(I_{\tau_t}\) given \(Y\) has the arcsine density \eqref{eq:arcsine}
with \(b=I_t\).
With \(u=I_s\) and \(\mathrm du=Y_s^2\mathrm ds\), this yields
\begin{equation}\label{eq:tau}
 \Prob(\tau_t\in\mathrm ds\mid Y)
 =\frac{Y_s^2}{\pi\sqrt{I_s(I_t-I_s)}}\dd s,\qquad 0<s<t.
\end{equation}
Multiply by \(Y_s\), integrate and apply Tonelli's theorem. For each
fixed \(s\in(0,t)\), independent increments at \(s\) give
\[
 I_t-I_s=Y_s^2 I'_{t-s},\qquad
 I'_{t-s}=\int_0^{t-s}\exp\!\bigl(2(W_{s+u}-W_s)-u\bigr)\dd u.
\]
Here \(I'_{t-s}\) is independent of the past at \(s\) and distributed
as \(I_{t-s}\). Factoring the expectation at the deterministic integration time \(s\)
therefore gives
\[
 \pi\,\E Y_{\tau_t}
 =\int_0^t\E\!\left[\frac{Y_s^3}{\sqrt{I_s(I_t-I_s)}}\right]\dd s
 =\int_0^t\E\!\left[\frac{Y_s^2}{\sqrt{I_s}}\right]F(t-s)\dd s
 =(F*F)(t),
\]
where the last equality is Lemma~\ref{lem:reversal}.
Proposition~\ref{prop:height} gives \eqref{eq:area}.

For the perimeter, Bhattacharjee, Versendaal and Wade
\cite[Theorem~1]{BVW} give \(\ell(t)=\sqrt{8\pi}\,\E\sqrt{I_t}\).
Integrating the pathwise derivative of \(\sqrt{I_s}\) from
\(\varepsilon\) to \(t\) and letting \(\varepsilon\downarrow0\) gives
\[
 \sqrt{I_t}=\frac12\int_0^t\frac{Y_s^2}{\sqrt{I_s}}\dd s .
\]
Tonelli's theorem and Lemma~\ref{lem:reversal} now show that
\(\ell(t)=\sqrt{2\pi}\int_0^t F(s)\dd s\). Continuity of \(F\)
gives the stated derivative. Substitution in \eqref{eq:area}
proves \eqref{eq:perarea}.
\end{proof}

\section{Laplace transforms and inversion}\label{sec:transform}

\subsection{At an exponential time}

\begin{proof}[Proof of Corollary~\ref{cor:exp}]
Write \(\widehat F(\lambda)=\int_0^\infty e^{-\lambda t}F(t)\dd t\).
The bound \eqref{eq:bound} at zero and monotonicity on \([1,\infty)\)
give \(\widehat F(\lambda)<\infty\). Applying Tonelli's theorem to
\eqref{eq:area} and to the integral formula for \(\ell\) yields
\begin{equation}\label{eq:laplace-pair}
 \widehat a(\lambda)+\frac{2\pi}{\lambda}=2\widehat F(\lambda)^2,
 \qquad
 \E\,\per(H_{T_\lambda})=\sqrt{2\pi}\,\widehat F(\lambda).
\end{equation}
For the second identity we used
\(\int_s^\infty\lambda e^{-\lambda t}\dd t=e^{-\lambda s}\).
Integration over the independent time gives
\(\E\,\area(H_{T_\lambda})=\lambda\widehat a(\lambda)\), proving
\eqref{eq:exp-per}.

Bhattacharjee, Versendaal and Wade \cite[Corollary~1, Eq.~(9)]{BVW}
give the perimeter at this same exponential time. By
\(\Gamma(u+1)=u\Gamma(u)\), their expression is \(2\pi/\lambda\) times
the square of the gamma quotient in \eqref{eq:transform}.
Substitution in \eqref{eq:exp-per} proves \eqref{eq:transform}.
At \(\lambda=1\) that quotient is \(\Gamma(3/2)/\Gamma(1)=\sqrt\pi/2\).
\end{proof}

\subsection{Inversion at fixed time}
\begin{proof}[Proof of Theorem~\ref{thm:fixed-time}]
Write \(u=\sqrt{1+8\zeta}/4\), with the principal square root, and
\(R(u)=\Gamma(u+3/4)/\Gamma(u+1/4)\). The transforms are
\begin{equation}\label{eq:gamma-transforms}
 \zeta\widehat a(\zeta)=\frac{4\pi}{\zeta}R(u)^4-2\pi,\qquad
 \zeta\widehat\ell(\zeta)=\frac{2\pi}{\zeta}R(u)^2 .
\end{equation}
On the plane cut along \((-\infty,-1/8]\), \(\operatorname{Re}u>0\)
and the gamma quotient is analytic. At \(\zeta=0\) we have \(u=1/4\)
and \(R(1/4)=1/\sqrt\pi\), so the simple pole terms are
\(4/(\pi\zeta)\) and \(2/\zeta\), respectively.

On the upper bank of the cut write \(\zeta=-s+i0\), with \(s>1/8\).
Then \(u=i\sqrt{8s-1}/4=ib\). Euler's reflection formula
\cite[Eq.~(5.5.3)]{DLMF} at \(1/4+ib\) gives
\[
 R(ib)=\frac{|\Gamma(3/4+ib)|^2}{\pi}\sin(\pi/4+i\pi b).
\]
The square of this sine is \((1+i\sinh(2\pi b))/2\), so its square
and fourth power have the same imaginary part, \(\sinh(2\pi b)/2\).
Substitution into the transforms gives
\[
 -\frac1\pi\operatorname{Im}\bigl[\zeta\widehat a(\zeta)\bigr]=s\,w_a(s),
 \qquad
 -\frac1\pi\operatorname{Im}\bigl[\zeta\widehat\ell(\zeta)\bigr]=s\,w_\ell(s)
 \qquad(\zeta=-s+i0).
\]

Let \(H\) denote either transform with its pole term subtracted, so
that \(H\) is analytic at zero. Fix a real \(z>0\). The keyhole
contour \(C\) in Figure~\ref{fig:keyhole} consists of two circular
arcs centred at \(-1/8\), of radii \(\varepsilon<1/8\) and
\(\rho>z+1/8\). Horizontal segments at heights \(\pm\delta\), with
\(0<\delta<\varepsilon\), join the arcs along the cut. The contour
encloses \(z\), so Cauchy's integral formula gives
\[
 H(z)=\frac1{2\pi i}\oint_C\frac{H(\zeta)}{\zeta-z}\dd\zeta .
\]

\begin{figure}[htbp]
\centering
\begin{tikzpicture}[scale=1.18,line cap=round,line join=round,>=stealth,
  every node/.style={font=\small},contour/.style={inkblue,line width=.9pt}]
  \def\outerradius{1.96}
  \def\innerradius{0.47}
  \def\bankoffset{0.095}
  \pgfmathsetmacro{\outerangle}{180-asin(\bankoffset/\outerradius)}
  \pgfmathsetmacro{\innerangle}{180-asin(\bankoffset/\innerradius)}
  \pgfmathsetmacro{\banklength}{\innerradius*cos(\innerangle)
                              - \outerradius*cos(\outerangle)}
  \def\keyholepath{(\outerangle:\outerradius) -- ++(\banklength,0)
    arc[start angle=\innerangle,end angle=-\innerangle,radius=\innerradius]
    -- ++(-\banklength,0)
    arc[start angle=-\outerangle,end angle=\outerangle,radius=\outerradius] -- cycle}
  \fill[inkblue!5] \keyholepath;
  \draw[black!55,densely dashed] (-2.86,0) -- (0,0);
  \node[above,inner sep=2pt] at (-2.43,0) {cut};
  \draw[black!50,->] (0,0) -- (2.55,0)
    node[right,text=black] {\(\operatorname{Re}\zeta\)};
  \draw[contour] \keyholepath;
  \draw[contour,->] (-1.47,\bankoffset) -- (-1.03,\bankoffset);
  \draw[contour,->] (-1.03,-\bankoffset) -- (-1.47,-\bankoffset);
  \draw[contour,->] (94:\innerradius)
    arc[start angle=94,end angle=47,radius=\innerradius];
  \draw[contour,->] (84:\outerradius)
    arc[start angle=84,end angle=103,radius=\outerradius];
  \draw[contour,->] (-60:\outerradius)
    arc[start angle=-60,end angle=-42,radius=\outerradius];
  \node[above,text=inkblue,font=\footnotesize,inner sep=4pt] at (-1.17,\bankoffset) {upper bank};
  \node[below,text=inkblue,font=\footnotesize,inner sep=4pt] at (-1.17,-\bankoffset) {lower bank};
  \node[below right,inner sep=1pt,text=inkblue] at (-35:\innerradius)
    {\(C_\varepsilon\)};
  \node[above right,inner sep=1pt,text=inkblue] at (48:\outerradius)
    {\(C_\rho\)};
  \draw[fill=white] (0,0) circle (1.4pt);
  \node[below,inner sep=1.5pt] at (0,0) {\(-1/8\)};
  \draw[black!70] (.80,-.045) -- (.80,.045);
  \node[below,inner sep=2pt] at (.80,0) {\(0\)};
  \fill (1.32,0) circle (1.5pt) node[above,inner sep=2pt] {\(z\)};
\end{tikzpicture}
\caption{The positively oriented contour \(C\) in the \(\zeta\)-plane.
The horizontal banks lie a distance \(\delta\) above and below the
dashed cut.}\label{fig:keyhole}
\end{figure}
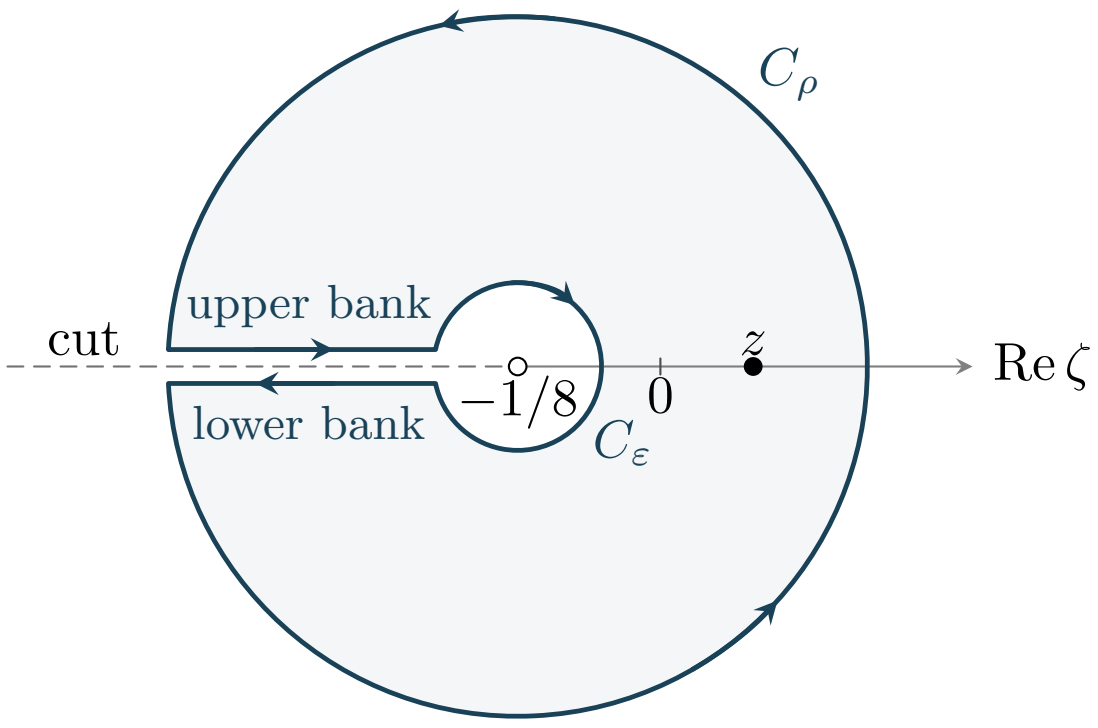

With the radii fixed, first let \(\delta\downarrow0\) so that the
horizontal segments approach opposite sides of the cut.
On the clockwise inner arc \(C_\varepsilon\), \(u\to0\) as
\(\varepsilon\downarrow0\) and \(R(0)\) is finite. The integrand
\(H(\zeta)/(\zeta-z)\) stays bounded, so this arc contributes
\(O(\varepsilon)\).

On the counterclockwise outer arc \(C_\rho\), Stirling's formula gives
\(R(u)^4=u^2+O(1)\) and \(R(u)^2=u+O(|u|^{-1})\) uniformly for
\(|\arg u|\le\pi/2\). Since \(u^2=\zeta/2+1/16\), the leading term
in \(4\pi R(u)^4/\zeta\) cancels the constant \(-2\pi\) in the area
transform. Thus \(H(\zeta)=O(\rho^{-1})\) for area and
\(H(\zeta)=O(\rho^{-1/2})\) for perimeter. The arc has length
\(O(\rho)\) and \(1/|\zeta-z|=O(\rho^{-1})\), so its integral tends
to zero in both cases.

Only the two banks remain. Writing \(\zeta=-s\pm i0\) gives
\({\mathrm d}\zeta/(\zeta-z)={\mathrm d}s/(s+z)\). On the upper bank
the path runs toward \(-1/8\), so \(s\) decreases. On the lower bank
it runs away from \(-1/8\), so \(s\) increases. Letting
\(\varepsilon\downarrow0\) and \(\rho\to\infty\) therefore gives
\[
 \begin{aligned}
 H(z)&=\frac1{2\pi i}\int_{1/8}^{\infty}
      \frac{H(-s-i0)-H(-s+i0)}{s+z}\dd s\\
     &=-\frac1{\pi}\int_{1/8}^{\infty}
      \frac{\operatorname{Im}H(-s+i0)}{s+z}\dd s ,
 \end{aligned}
\]
since the lower boundary value is the conjugate of the upper one.
The pole terms are real on the cut, so the imaginary parts computed
above give
\begin{equation}\label{eq:cut-transforms}
 \begin{aligned}
 z\widehat a(z)-\frac4{\pi z}
    &=\int_{1/8}^\infty\frac{s\,w_a(s)}{z+s}\dd s,\\
 z\widehat\ell(z)-\frac2z
    &=\int_{1/8}^\infty\frac{s\,w_\ell(s)}{z+s}\dd s .
 \end{aligned}
\end{equation}
Both weights are integrable. They are \(O(\sqrt{s-1/8})\) near \(1/8\),
and at infinity
Stirling's formula gives \(w_a(s)=O(s^{-1}e^{-2\pi b})\) and
\(w_\ell(s)=O(s^{-3/2})\).

Divide by \(z\). The factor \(s/[z(z+s)]=1/z-1/(z+s)\) is the
Laplace transform of \(1-e^{-st}\). Tonelli's theorem and uniqueness
of the Laplace transform now give both identities. The right sides
are continuous by integrability of the weights. On the left,
continuity of \(a\) for \(t>0\) follows from \(s=tu\) in
\eqref{eq:area} and the bound \eqref{eq:bound}, and continuity of
\(\ell\) follows from Theorem~\ref{thm:area}. Thus the identities
hold at every \(t>0\), and both sides vanish at zero.
\end{proof}

\begin{example}[Unit time]\label{ex:fixed-unit}
With \(s=1/8+2b^2\), quadrature in Theorem~\ref{thm:fixed-time} gives
\[
 a(1)\simeq1.49968849,\qquad \ell(1)\simeq5.40574986 .
\]
For the perimeter, \eqref{eq:weight-masses} gives
\(\ell(1)=2+8\log 2-\int_{1/8}^\infty e^{-s}w_\ell(s)\dd s\).
Truncating this last integral at \(s=30\) omits at most
\(8(\log 2)e^{-30}<6\cdot10^{-13}\).
\end{example}

\section{Short- and long-time asymptotics}\label{sec:asymptotics}

\subsection{Short times}

\begin{proof}[Proof of \eqref{eq:short}]
Put \(G(t)=\sqrt t\,F(t)\). Brownian scaling in \eqref{eq:functional}
gives, for \(\varepsilon>0\),
\[
 G(\varepsilon^2)
 =\E\left[\left(\int_0^1 e^{2\varepsilon W_u-\varepsilon^2u}
                     \dd u\right)^{-1/2}\right].
\]
At \(\varepsilon=0\) the expression on the right equals one, so put
\(G(0)=1\).
The right side is even in \(\varepsilon\), since \(W\) and \(-W\)
have the same law. It is also smooth near zero. Indeed, write
\(M=\sup_{0\le u\le1}|W_u|\). For \(|\varepsilon|\le1\) the integral
inside the expectation is at least \(e^{-2M-1}\). For each fixed \(k\),
differentiating its inverse square root \(k\) times gives a bound of
the form \(C_k(1+M)^k e^{C_k(1+M)}\). This is integrable by the
reflection principle, so we may differentiate under the expectation.

The odd Taylor coefficients vanish. Expanding through degree five
in \(\varepsilon\) and setting \(t=\varepsilon^2\) therefore gives
\[
 G(t)=1+At+Bt^2+O(t^3).
\]
To pass from \(F\) to the area, set \(s=tu\) in \eqref{eq:area}.
The factor \(t\) in \(\mathrm ds\) cancels the one in
\(\sqrt{s(t-s)}=t\sqrt{u(1-u)}\), giving
\[
 a(t)+2\pi
 =2\int_0^1 G(tu)G(t(1-u))\frac{\dd u}{\sqrt{u(1-u)}} .
\]
The linear terms in the product add to \(At\). Their product also
contributes at second order, giving
\[
 G(tu)G(t(1-u))
 =1+At+t^2\bigl[B\{u^2+(1-u)^2\}+A^2u(1-u)\bigr]+O(t^3).
\]
The error is uniform for \(0\le u\le1\), since both arguments of \(G\)
are at most \(t\). The weight \(2\,\mathrm du/\sqrt{u(1-u)}\) has
total mass \(2\pi\). The constant term thus cancels the \(2\pi\) on
the left, and integration preserves the \(O(t^3)\) error. In particular,
\(a(t)=c_1t+c_2t^2+O(t^3)\).

Since \(a\ge0\) and \(\widehat a(1)<\infty\), the integer-power version
of Watson's lemma \cite[Section~2.3(ii)]{DLMF} gives
\[
 \lambda\widehat a(\lambda)
 =\frac{c_1}{\lambda}+\frac{2c_2}{\lambda^2}+O(\lambda^{-3})
 \qquad(\lambda\to\infty).
\]

To compute these coefficients from \eqref{eq:transform}, put
\(u=\sqrt{1+8\lambda}/4\). For fixed \(x\), the shifted Stirling
expansion \cite[Eq.~(5.11.8)]{DLMF} is
\[
 \log\Gamma(u+x)\sim
 (u+x-\tfrac12)\log u-u+\tfrac12\log(2\pi)
 +\sum_{j=1}^\infty
   \frac{(-1)^{j+1}B_{j+1}(x)}{j(j+1)u^j}
 \qquad(u\to\infty),
\]
where \(B_j\) denotes the \(j\)th Bernoulli polynomial. At the two
shifts in \eqref{eq:transform} this gives
\[
\begin{aligned}
 \log\Gamma(u+\tfrac34)
 &=(u+\tfrac14)\log u-u+\tfrac12\log(2\pi)
                  -\frac1{96u}+\frac1{128u^2}\\
 &\qquad+\frac7{46080u^3}-\frac5{4096u^4}
                  -\frac{31}{2580480u^5}+O(u^{-6}),\\[3pt]
 \log\Gamma(u+\tfrac14)
 &=(u-\tfrac14)\log u-u+\tfrac12\log(2\pi)
                  -\frac1{96u}-\frac1{128u^2}\\
 &\qquad+\frac7{46080u^3}+\frac5{4096u^4}
                  -\frac{31}{2580480u^5}+O(u^{-6}).
\end{aligned}
\]
By \(B_j(1-x)=(-1)^j B_j(x)\), the odd inverse powers cancel on subtraction. Thus
\[
 \log\frac{\Gamma(u+3/4)}{\Gamma(u+1/4)}
 =\tfrac12\log u+\frac1{64u^2}-\frac5{2048u^4}+O(u^{-6}).
\]
Multiplying by four and using \(e^x=1+x+x^2/2+O(x^3)\) gives
\[
 \left[\frac{\Gamma(u+3/4)}{\Gamma(u+1/4)}\right]^4
 =u^2+\frac1{16}-\frac1{128u^2}+O(u^{-4}).
\]
Since \(u^2=\lambda/2+1/16\), the leading term in
\eqref{eq:transform} cancels its \(-2\pi\), and
\[
 \lambda\widehat a(\lambda)
 =\frac{\pi}{2\lambda}-\frac{\pi}{16\lambda^2}+O(\lambda^{-3}).
\]
Comparison gives \(c_1=\pi/2\) and \(c_2=-\pi/32\).
\end{proof}

\begin{remark}[Higher-order terms]
The same argument gives the short-time expansion to any prescribed
finite order \(N\ge1\). Taylor expansion through degree \(2N+1\) in
\(\varepsilon\) gives a remainder \(O(t^{N+1})\), uniform in the
rescaled convolution. By Watson's lemma the coefficient of \(t^k\)
in \(a(t)\) is the coefficient of \(\lambda^{-k}\) in the Stirling
expansion of \(\lambda\widehat a(\lambda)\) divided by \(k!\).
For instance, the coefficient of \(\lambda^{-3}\) is \(5\pi/64\),
so the next term in \eqref{eq:short} is \(5\pi t^3/384\).
\end{remark}

\subsection{Long times}
\begin{proof}[Proof of \eqref{eq:long}]
By \eqref{eq:fixed-area} and monotone convergence,
\[
 \lim_{t\to\infty}\left(a(t)-\frac{4t}{\pi}\right)
 =\int_{1/8}^\infty w_a(s)\dd s .
\]
To evaluate the integral, let \(z\downarrow0\) in
\eqref{eq:cut-transforms}. Since \(s/(s+z)\uparrow1\), the two
integrals increase to the total masses of the weights.

In \eqref{eq:gamma-transforms} the two gamma arguments at \(z=0\)
are \(1\) and \(1/2\), each with derivative one. The quotient has value
\(1/\sqrt\pi\) there, and its logarithmic derivative is
\((\log\Gamma)'(1)-(\log\Gamma)'(1/2)=2\log 2\)
\cite[Eqs.~(5.4.12)--(5.4.13)]{DLMF}. Thus
\[
 R\!\left(\frac{\sqrt{1+8z}}4\right)
   =\frac1{\sqrt\pi}\bigl(1+2z\log 2+O(z^2)\bigr).
\]
Substitution in the two transforms gives
\begin{equation}\label{eq:weight-masses}
 \begin{aligned}
 \int_{1/8}^\infty w_a(s)\dd s
 &=\lim_{z\downarrow0}\left(z\widehat a(z)-\frac4{\pi z}\right)
   =\frac{32\log 2}{\pi}-2\pi,\\
 \int_{1/8}^\infty w_\ell(s)\dd s
 &=\lim_{z\downarrow0}\left(z\widehat\ell(z)-\frac2z\right)
   =8\log 2 .
 \end{aligned}
\end{equation}
The first identity gives \eqref{eq:long}.
\end{proof}

\begin{samepage}
\begin{remark}[The large-time remainder]
Combining \eqref{eq:fixed-area} and \eqref{eq:weight-masses} gives the
exact error
\[
 \frac{4t}{\pi}+\frac{32\log 2}{\pi}-2\pi-a(t)
    =\int_{1/8}^\infty e^{-st}w_a(s)\dd s .
\]
For every \(t\ge0\) the error lies between zero and
\((32\log 2/\pi-2\pi)e^{-t/8}\). Write \(s=1/8+h\), so \(b=\sqrt{h/2}\).
The functions \(\sinh(2\pi b)/b\) and
\(\Gamma(3/4+ib)\Gamma(3/4-ib)\) are even and analytic near \(b=0\).
Thus \(w_a(1/8+h)\) is \(\sqrt h\) times a power series in \(h\), beginning
with
\[
 w_a(1/8+h)=\frac{128\sqrt2\,\Gamma(3/4)^8}{\pi^3}
                  \sqrt h\,\bigl(1+O(h)\bigr).
\]
The contribution away from \(h=0\) is exponentially smaller. Integrating
each power of \(h\) by \(\int_0^\infty e^{-th}h^\nu\dd h=
\Gamma(\nu+1)t^{-\nu-1}\) gives the expansion to any fixed order. In
particular,
\[
 \frac{4t}{\pi}+\frac{32\log 2}{\pi}-2\pi-a(t)
 =\frac{64\sqrt2\,\Gamma(3/4)^8}{\pi^{5/2}}\,
    \frac{e^{-t/8}}{t^{3/2}}\bigl(1+O(t^{-1})\bigr)
       \qquad(t\to\infty).
\]
\end{remark}
\end{samepage}

\section*{Declaration on the use of generative AI}
The author formulated the expected-area problem, identified the
independent geometric interest of the support-height identity, and
proposed extending the method to the fixed-time perimeter. OpenAI's
ChatGPT obtained the mathematical results of this study, developed
their proofs and drafted the manuscript. The author directed the
comparison with earlier curvature formulas and the revisions that
clarified the scope of the results and simplified the proofs.
The author takes full responsibility for the mathematical content,
the attribution of prior work and the final text.

\end{document}